\documentclass[11pt,a4paper]{article}
\usepackage[T1]{fontenc}
\usepackage[utf8]{inputenc}
\usepackage{lmodern}
\usepackage[margin=29mm]{geometry}
\usepackage{amsmath,amssymb,amsthm,mathtools}
\usepackage{enumitem}
\usepackage{tikz-cd}
\usepackage[hidelinks,unicode]{hyperref}
\usepackage{comment}
\numberwithin{equation}{section}
\newtheorem{theorem}{Theorem}[section]
\newtheorem{proposition}[theorem]{Proposition}
\newtheorem{lemma}[theorem]{Lemma}
\newtheorem{corollary}[theorem]{Corollary}
\theoremstyle{remark}
\newtheorem{remark}[theorem]{Remark}
\newcommand{\bC}{\mathbb C}
\newcommand{\bZ}{\mathbb Z}
\newcommand{\cO}{\mathcal O}
\newcommand{\cC}{\mathcal C}
\newcommand{\kk}{\mathbf k}
\newcommand{\GL}{\operatorname{GL}}
\newcommand{\Gr}{\operatorname{Gr}}
\newcommand{\Val}{\operatorname{Val}}
\newcommand{\vol}{\operatorname{vol}}
\newcommand{\id}{\operatorname{id}}
\newcommand{\Sine}{\mathsf S}
\newcommand{\D}{\mathsf D}
\newcommand{\Radon}{\mathsf R}
\newcommand{\dd}{\,d}

\def\RR{\mathbb{R}}
\def\CC{\mathbb{C}}

\def\FF{\mathbb{F}}

\def\Lam{\Lambda}

\theoremstyle{definition}

\theoremstyle{conjecture}

\theoremstyle{principle}

\DeclareMathOperator{\degV}{deg_V}
\newcommand{\qbinom}[2]{\genfrac{[}{]}{0pt}{}{#1}{#2}_{q}}
\newcommand{\ind}{\mathbf 1}
\newlist{paragraphlist}{enumerate}{1}
\setlist[paragraphlist]{label=\arabic*., leftmargin=*}
\setlist[enumerate]{label=\textup{(\arabic*)},leftmargin=*,itemsep=5pt}
\hypersetup{
  pdftitle={Mixed hard Lefschetz and Hodge-Riemann relations for non-Archimedean valuations},
  pdfsubject={Finite-module positivity and mixed Lefschetz and Hodge-Riemann theorems}
}

\title{Mixed hard Lefschetz and mixed Hodge--Riemann
relations for the space of non-Archimedean valuations}

\author{Semyon Alesker \footnote{Partially supported by ISF grant  743/22, the  US - Israel BSF grant 2018115, and NSF-BSF grant 2025788.}
\\  { \normalsize Department of Mathematics, Tel Aviv University, Ramat Aviv}
\\  { \normalsize 69978 Tel Aviv, Israel }
\\ {\normalsize e-mail: semyon@tauex.tau.ac.il }}

\begin{document}
\maketitle

\begin{abstract}
In \cite{alesker-bernstein} the non-Archimedean analogue of the space of valuations on convex sets was introduced.
In \cite{alesker-non-arch} the operation of product on this space was introduced making this space a graded algebra satisfying the Poincar\'e duality.
In this paper, mixed hard Lefschetz and mixed Hodge-Riemann properties are proven for this algebra.
\end{abstract}

\section{Introduction and the main theorem}\label{sec:introduction}

\begin{paragraphlist}

\item A K\"ahler package is an algebra over the real or complex numbers with a finite (bi)grading that satisfies Poincar\'e duality, the hard Lefschetz theorem, and the Hodge--Riemann relations.

We state below a general definition of a K\"ahler package in the commutative graded setting. Although this definition does not encompass many examples arising in algebraic geometry, it is sufficient for our purposes.

K\"ahler packages are typically rare, and proving their existence is often highly non-trivial.
Originally, examples of K\"ahler packages were provided by the cohomology algebras of compact K\"ahler (for example, complex projective) manifolds; see, for example, \cite{griffiths-harris}.
Later, examples of a different nature were discovered in combinatorics and convex geometry, in particular in the theory of valuations on convex sets.

 Relevant work in combinatorics includes \cite{stanley, mcmullen-89, mcmullen-93, karu-2004, adiprasito-huh-katz, huh-icm}.
 In some of these works, long-standing conjectures in combinatorics were solved by constructing a K\"ahler package or some of its constituent structures.

The K\"ahler packages constructed in the theory of valuations on convex sets strongly influenced the present work. Several constructions used in this paper have direct analogues in that theory.
However, from a technical point of view, the present paper is independent of that theory, and no prior knowledge of it is required. Relevant analogies from the theory of valuations on convex sets will be mentioned below as needed.

The main result of this work is Theorem \ref{thm:main}, which establishes the mixed hard Lefschetz property and the mixed Hodge-Riemann relations in a new setting.
We begin by reviewing the relevant background.

\item Let $$A=A_0\oplus A_1\oplus \dots\oplus A_n$$ be a commutative graded algebra over $\RR$, i.e.,
\begin{eqnarray}\label{E:garded-alg}
A_i\cdot A_j\subset A_{i+j}.
\end{eqnarray}
Assume that $A_0=\RR$ and $\dim A_n=1$. We also assume that $A_n$ is oriented, so that the notion of a positive element of $A_n$ is well defined.

\item One says that $A$ satisfies Poincar\'e duality if the bilinear pairing
$$A_i\times A_{n-i}\to A_n$$
given by multiplication is non-degenerate. That is, for every nonzero element $x\in A_i$, there exists $y\in A_{n-i}$ such that $x\cdot y\ne 0$.
\begin{remark}
If $A$ is finite dimensional, Poincar\'e duality implies that
$$\dim A_i=\dim A_{n-i}.$$
\end{remark}

\item
Fix a non-empty subset $\cC\subset A_1$ (often a convex cone).
One says that $A$ satisfies the mixed hard Lefschetz property with respect to $\cC$ if for every $i<n/2$ and every choice of
$\omega_1,\dots,\omega_{n-2i}\in\cC$, the map $A_i\to A_{n-i}$ defined by
$$x\mapsto x\cdot \omega_1\cdot\dots\cdot \omega_{n-2i}$$
is an isomorphism.

If this property holds in the special case $\omega_1=\dots=\omega_{n-2i}$, then one says that $A$ satisfies the non-mixed hard Lefschetz property.

\begin{remark}
If $A$ is finite-dimensional, then the hard Lefschetz property, whether mixed or non-mixed, implies that
$$1=\dim A_0\leq \dim A_1\leq \dots \leq \dim A_{[n/2]}.$$
Applications of the hard Lefschetz property to combinatorics often proceed along these lines; see, for example, \cite{stanley}.
\end{remark}

\item One says that $A$ satisfies the mixed Hodge--Riemann relations with respect to $\cC$ if the following condition holds. Let $i\leq n/2$, and let $\omega_0,\omega_1,\dots,\omega_{n-2i}\in \cC$. Define the subspace $P_i\subset A_i$ of primitive elements by
\begin{eqnarray}\label{E:primitive}
P_i=\{x\in A_i|\,  x\cdot \omega_0\omega_1\cdot\dots\cdot \omega_{n-2i}=0\}.
\end{eqnarray}
Consider the quadratic form on $A_i$ with values in $A_n$:
\begin{eqnarray}\label{E:form-Q}
Q(x)=(-1)^ix^2\cdot \omega_1\cdot\dots\cdot \omega_{n-2i}.
\end{eqnarray}
One says that $A$ satisfies the mixed Hodge--Riemann relations if the restriction of $Q$ to $P_i$ is positive definite; that is,
\begin{eqnarray}\label{E:HR-gen}
Q(x)>0 \mbox{ for any } x\in P_i\backslash\{0\}.
\end{eqnarray}

One says that $A$ satisfies the non-mixed Hodge--Riemann relations if the above property holds in the special case
$$\omega_0=\omega_1=\dots=\omega_{n-2i}.$$

 In this paper, we will work with algebras over $\CC$ obtained by complexifying a real graded algebra. In this setting, the definition (\ref{E:form-Q}) of the quadratic form $Q$ should be replaced by
$$Q(x)=(-1)^ix\cdot \bar x \cdot \omega_1\cdot\dots\cdot \omega_{n-2i},$$
where $\bar x$ denotes the complex conjugate of $x$. This defines a Hermitian form.

\begin{remark}
\begin{enumerate}
\item The well-known Khovanskii--Teissier argument derives the Alexandrov--Fenchel inequality for mixed volumes of convex bodies from a special case of the non-mixed Hodge--Riemann relations for toric varieties; see, for example, \cite{burago-zalgaller}, \S 27.

\item The mixed Hodge--Riemann relations for valuations on convex sets also imply the Alexandrov--Fenchel inequality; see \cite{kotrbaty-conj}, Corollary 8.1. They further imply new inequalities for mixed volumes of convex bodies; see \cite{alesker-isr-ineq, kotrbaty-wannerer-AF}.

\item For applications of the non-mixed Hodge--Riemann relations to the combinatorics of matroids, see \cite{adiprasito-huh-katz}.
\end{enumerate}
\end{remark}

\item Let us provide some background specific to the present paper.
Let $\FF$ be a non-Archimedean local field. Let $\cO\subset \FF$ be its ring of integers.
Let $V$ be an $n$-dimensional vector space over $\FF$. In \cite{alesker-bernstein}, J. Bernstein and the author introduced a graded vector space
$$Val^\infty(V)=\oplus_{i=0}^n Val^\infty_i(V),$$
where $Val^\infty_0(V)$ and $Val^\infty_n(V)$ are one-dimensional, while all other summands are infinite-dimensional. In fact, $Val^\infty_0(V)=\CC$, and $Val^\infty_n(V)$ is the space of $\CC$-valued
Lebesgue measures on $V$, also denoted by $D(V)$.

The space $Val^\infty_i(V)$ is an irreducible representation of the group $GL(V)$ of invertible linear transformations of $V$.
It was introduced in \cite{alesker-bernstein} as the space of sections of line bundles over appropriate Grassmannians of linear subspaces of $V$. The space $Val^\infty(V)$ is intended to be an analogue of the space of translation-invariant even smooth valuations on convex sets.

In \cite{alesker-non-arch}, the author introduced two multiplicative structures: the product $\cdot$ on $Val^\infty(V)$ and the convolution $\ast$ on $Val^\infty(V)\otimes D(V)^*$. The construction of the product was motivated by the analogous product on translation-invariant smooth valuations on convex sets introduced by the author in \cite{alesker-04}, while the construction of the convolution was motivated by the analogous convolution on the corresponding space of valuations on convex sets introduced by Bernig and Fu in \cite{bernig-fu-convol}.

$(Val^\infty(V),\cdot)$ is a graded algebra in the sense of (\ref{E:garded-alg}).
The convolution satisfies an analogous property, with degree replaced by codegree.
Both the product and the convolution satisfy Poincar\'e duality \cite{alesker-non-arch}, just as in the case of valuations on convex sets \cite{alesker-04, bernig-fu-convol}.

The product and the convolution are related by a Fourier-type transform. More precisely, the author constructed in \cite{alesker-non-arch} an isomorphism of algebras
\begin{eqnarray}\label{E:fourier}
\FF\colon (Val^\infty(V),\cdot)\tilde\to (Val^\infty(V^\vee)\otimes D(V^\vee)^*,\ast),
\end{eqnarray}
where $V^\vee$ denotes the dual space of $V$. The isomorphism $\FF$ commutes with the action of $GL(V)$ on both spaces.
Consequently, any property of the K\"ahler package established for either the product or the convolution immediately implies the corresponding property for the other operation. For this reason, we will continue the detailed discussion only for the product.

For valuations on convex sets, the Fourier transform was constructed by the author in \cite{alesker-jdg-03, alesker-fourier}. A different and simpler construction was later given by Faifman and Wannerer \cite{faifman-wannerer}.

\item
An open compact $\cO$-submodule $\Lam\subset V$ is called lattice.  The subspace of elements of $Val^\infty_i(V)$ fixed by  the subgroup of transformations preserving $\Lam$,
$$GL(\Lam)=\{g\in GL(V)\mid g(\Lam)=\Lam\}$$
is one dimensional. We denote by $V_{\Lam,i}$ the unique generator of this subspace such that for any $i$-dimensional subspace $E\subset V$ the restriction of
$V_{\Lam,i}$ to $E$ is the Lebesgue measure on $E$ taking value 1 on $E\cap \Lambda$ (see \cite[\S 7.7]{AleskerHR}).

Consider the convex cone
\begin{equation}\label{eq:cone1}
  \cC(V)=\left\{
    \sum_{\alpha=1}^{N}a_\alpha V_{\Lambda_\alpha,1}:
    N\geq1,\ a_\alpha>0
  \right\}\subset\Val^\infty_{1}(V).
\end{equation}
All its elements are real. Terms with coefficient zero may be omitted.

Let us fix a positive Lebesgue measure $\nu_V$ on $V$. Define the linear functional $\degV\colon Val^\infty_n(V)\to \CC$ by
$$\degV(\eta)=\frac{\eta}{\nu_V}.$$

\item
We now state the main results of this paper.

\begin{theorem}\label{thm:main}
Let $0\leq i\leq n/2$ and $r=n-2i$.
\begin{enumerate}
\item\label{i:mHL} For any $\omega_1,\ldots,\omega_r\in\cC(V)$, multiplication is an
isomorphism
\begin{equation}\label{eq:mixed-hl}
  \Val^\infty_{i}(V)\longrightarrow\Val^\infty_{n-i}(V),\qquad
  \varphi\longmapsto\varphi\omega_1\cdots\omega_r.
\end{equation}
If $r=0$, this is the identity.
\item\label{i:mHR} For any $\omega_0,\omega_1,\ldots,\omega_r\in\cC(V)$, put
$\Omega=\omega_1\cdots\omega_r$, with $\Omega=1$ if $r=0$.
The Hermitian form
\begin{equation}\label{eq:mixed-form}
  B_\Omega(x,y)=(-1)^i\degV(\overline{x}y\Omega)
\end{equation}
is positive definite on
\begin{equation}\label{eq:mixed-primitive}
  P^i(\omega_0,\Omega)
  =\ker\bigl(\omega_0\Omega:
       \Val^\infty_{i}(V)\longrightarrow\Val^\infty_{n-i+1}(V)\bigr).
\end{equation}
\end{enumerate}
\end{theorem}

\item
The author proved the non-mixed case of Theorem \ref{thm:main}\ref{i:mHL}, in which $\omega_1=\dots=\omega_r=V_{\Lambda,1}$, in \cite{alesker-non-arch}.
The author also proved the special case of Theorem \ref{thm:main}(\ref{i:mHR}) with $i=1$ and $\omega_0=\omega_1=\dots=\omega_r=V_{\Lambda,1}$ in \cite{AleskerHR}.
Both papers used methods different from the one used here.

\item
Theorem \ref{thm:main}\ref{i:mHL} is motivated by the analogy with the theory of valuations on convex sets. Special cases of the (non-mixed) hard Lefschetz theorem were proved by the author in \cite{alesker-jdg-03, alesker-hard-Lefschetz} and by Bernig and Br\"ocker \cite{bernig-broecker}.
More recently, Kotrbat\'y \cite{kotrbaty-conj} conjectured the more general mixed hard Lefschetz theorem. In was recently proven by Bernig, Kotrbat\'y, and Wannerer \cite{bernig-kotrbaty-wannerer}.

Kotrbat\'y \cite{kotrbaty-conj} also conjectured mixed Hodge--Riemann relations for valuations on convex sets and proved them in a special non-mixed case.
Subsequently, Kotrbat\'y and Wannerer \cite{kotrbaty-wannerer} proved another non-mixed case.
Finally, Bernig, Kotrbat\'y, and Wannerer \cite{bernig-kotrbaty-wannerer} proved Kotrbat\'y's conjecture in full for valuations on convex sets.

\item
{\bf AI disclosure.} The starting point of this work was a conjecture formulated by the author in \cite{AleskerHR} as part of his project to construct a non-Archimedean analogue of the theory of valuations on convex sets.
The proof of Theorem  \ref{thm:main} is entirely due to ChatGPT (OpenAI). ChatGPT also proposed extending the conjecture to arbitrary elements of the cone \(\mathcal{C}(V)\), thereby allowing positive linear combinations of the lattice valuations \(V_{\Lambda,1}\) in each factor. This extension plays an important role in the proof. The author has personally checked the proof, understands the argument, and takes full responsibility for the mathematical content of the paper.

\end{paragraphlist}

\section{Grassmannians, Radon transforms, and sine transforms}
\label{sec:transforms}
The goal of this section is to state Theorem \ref{thm:analytic} and introduce the background needed for its formulation.

For the non-Archimedean local field $\FF$ with ring of integers $\cO$ we fix a uniformizer $\pi$ of the maximal ideal of $\cO$.
Let $\kk=\cO/\pi\cO$ be the residue field. Denote its cardinality by $q$. Let $|\cdot|$ be the only non-Archimedean norm on $\FF$ such that $|\pi|=\frac{1}{q}$.

For $0\leq t\leq n$, let $\Gr_t(V)$ be the Grassmannian of
$t$-dimensional linear subspaces of $V$. A lattice $\Lambda$ determines
the $\GL(\Lambda)$-invariant probability measure $d_\Lambda E$ on
$\Gr_t(V)$. Every function space on a Grassmannian in this paper consists of
complex-valued functions. Smooth means locally constant, and the Hermitian
inner product is conjugate-linear in the first variable:
\[
  \langle u,v\rangle_\Lambda=\int\overline{u(E)}v(E)\dd_\Lambda E.
\]
For $0\leq s\leq t\leq n$, the normalized Radon transform is
\begin{equation}\label{eq:radon}
  (\Radon^\Lambda_{s,t}f)(L)
   =\int_{\substack{P\in \Gr_{t}(V)\\L\subseteq P}}f(P)\dd\nu_{\Lambda,L}(P),
  \qquad L\in \Gr_{s}(V),
\end{equation}
where $\nu_{\Lambda,L}$ is the unique probability measure on the
indicated fiber invariant under the stabilizer of $L$ in $\GL(\Lambda)$. Thus $\Radon^\Lambda_{t,t}=\id$. By \cite{petrov-chernov}, $\Radon^\Lambda_{i,n-i}$
is an isomorphism.

For complementary-dimensional subspaces $E,P\subset V$, define
\begin{equation}\label{eq:sine-kernel}
  s_\Lambda(E,P)
   =\vol_\Lambda\bigl((E\cap\Lambda)+(P\cap\Lambda)\bigr).
\end{equation}
This number lies in $[0,1]$ and is zero when $E\cap P\ne0$.
We distinguish the scalar sine transform
\begin{equation}\label{eq:scalar-sine}
  (\Sine_{\Lambda,t}f)(E)
   =\int_{\Gr_{n-t}(V)}s_\Lambda(E,P)f(P)\dd_\Lambda P,
  \qquad E\in \Gr_{t}(V),
\end{equation}
from the valuation-valued sine transform
\[
  \D_{\Lambda,t}:C^\infty(\Gr_{n-t}(V))\longrightarrow\Val^\infty_{t}(V).
\]
Under the lattice trivialization of the valuation bundle, these are related by
\begin{equation}\label{eq:sine-trivialization}
  (\D_{\Lambda,t}f)|_E
   =(\Sine_{\Lambda,t}f)(E)\,\vol_{\Lambda\cap E}.
\end{equation}
Here $\vol_{\Lambda\cap E}$ denotes the density on $E$ giving mass $1$ to
$\Lambda\cap E$. The valuation-valued transform is an isomorphism; we use
the sine-transform results of
\cite[Proposition 6.3 and Section 7]{AleskerHR}. For $t=0,n$, the source and target are one-dimensional and the kernel
is identically $1$, so the same assertion holds directly at the endpoints.

Fix a lattice $\Lambda$ for the rest of this section and for
Sections~\ref{sec:finite-incidence}--\ref{sec:nonmixed}. Choose a basis so
that $V=\FF^n$ and $\Lambda=\cO^n$. In these sections abbreviate
$\Radon^\Lambda_{s,t}$ to $\Radon_{s,t}$, $\Sine_{\Lambda,t}$ to
$\Sine_t$, and omit $\Lambda$ from inner products. Put
\begin{equation}\label{eq:congruence}
  K_a=1+\pi^aM_n(\cO),\qquad a\geq1.
\end{equation}
Every smooth function on $\Gr_{t}(V)$, and every smooth valuation, is fixed by
some $K_a$. A finite collection is fixed by a common $K_a$.

\begin{theorem}\label{thm:analytic}
Let $1\leq i\leq n/2$, and let $f\in C^\infty(\Gr_{n-i}(V))$ satisfy
\begin{equation}\label{eq:analytic-primitive}
  \Radon_{i-1,n-i}f=0.
\end{equation}
If $f$ is $K_a$-invariant, then, with $R=\Radon_{i,n-i}$,
\begin{equation}\label{eq:uniform-bound}
  (-1)^i\langle f,\Sine_{n-i}Rf\rangle
   \geq\gamma_{n,i,a}\|Rf\|^2,
\end{equation}
where
\begin{equation}\label{eq:gamma}
  \gamma_{n,i,a}
   =q^{-ai}\prod_{j=1}^i(q^j-1)
      \frac{|\Gr_i((\cO/\pi^a\cO)^{n-i})|}
           {|\Gr_i((\cO/\pi^a\cO)^n)|}>0.
\end{equation}
In particular, if $f\ne0$, then
$(-1)^i\langle f,\Sine_{n-i}Rf\rangle>0$.
\end{theorem}

The final assertion follows from injectivity of $R$. The next three
sections prove the last theorem.

\section{Finite Grassmannians and incidence operators}\label{sec:finite-incidence}

For $m\geq1$ put $\cO_m=\cO/\pi^m\cO$. Let
$\Gr_t(\cO_m^n)$ denote the finite set of free rank-$t$ direct summands of
$\cO_m^n$. For $W\in \Gr_{t}(V)$, its reduction is
\begin{equation}\label{eq:reduction-subspace}
  W_m=\bigl((W\cap\Lambda)+\pi^m\Lambda\bigr)/\pi^m\Lambda.
\end{equation}
Reduction is surjective and its fibers are the $K_m$-orbits. Thus
$C^\infty(\Gr_{t}(V))^{K_m}=C(\Gr_{t}(\cO_m^n))$, with probability measures and inner
products preserved. Reduction also identifies the Radon transform on
these invariant functions with finite incidence averaging:
\begin{equation}\label{eq:finite-radon}
  (\Radon^{(m)}_{s,t}f)(L)
   =\frac{1}{\#\{P\in \Gr_{t}(\cO_m^n):L\subseteq P\}}
       \sum_{\substack{P\in \Gr_{t}(\cO_m^n)\\L\subseteq P}}f(P).
\end{equation}
Indeed, free flags over $\cO_m$ lift to lattice flags over $\cO$, and
the push-forward of the invariant probability measure is uniform.
We omit the superscript $(m)$ when the level is understood.

For a finite $\cO$-module $U$, let
\[
  \rho(U)=\dim_\kk(U/\pi U).
\]
This is the minimal number of generators, rather than the length of $U$.
If
$U\simeq\bigoplus_{j=1}^{\rho}\cO/\pi^{\lambda_j}\cO$ with
$\lambda_1\geq\cdots\geq\lambda_\rho>0$, its type is the partition
$\lambda=(\lambda_1,\ldots,\lambda_\rho)$. Define
$\rho(\lambda):=\rho(U)$ and $|U|=q^{\lambda_1+\cdots+\lambda_\rho}$.
The zero type has $\rho=0$.

Fix a type $\lambda$ with $\lambda_1\leq m$, and let
\[
  Z_{\lambda,m}
   =\{U\subseteq\cO_m^n|\, U\text{ has type }\lambda\}.
\]
\begin{remark}
The set $Z_{\lambda,m}$ is non-empty if and only if $\rho\leq n$ and $\lambda_1\leq m$.
\end{remark}

By \cite[Lemma 2.3]{BaderOnn}, the group $\GL_n(\cO_m)$ acts transitively on this set. Equip it with
uniform probability measure. For $\rho(\lambda)\leq t\leq n$, define the map $B_{\lambda,t}\colon C(\Gr_t(\cO_m^n))\to C(Z_{\lambda,m})$ by
\begin{equation}\label{eq:incidence-B}
  (B_{\lambda,t}f)(U)
    =\frac{1}{M_{\lambda,t}}
        \sum_{\substack{W\in \Gr_{t}(\cO_m^n)\\U\subseteq W}}f(W),
  \qquad
  M_{\lambda,t}=\#\{W\in \Gr_{t}(\cO_m^n):U\subseteq W\}.
\end{equation}
The count is positive and independent of the chosen $U$ of type $\lambda$.
The level $m$ is implicit in $B_{\lambda,t}$ and in the counts below.

\begin{lemma}\label{lem:stabilizer}
Let $\rho(\lambda)\leq t\leq n$. The natural action of
$\GL_n(\cO_m)$ on
\[
 \left\{(U,W)\in Z_{\lambda,m}\times\Gr_t(\cO_m^n):
 U\subseteq W\right\},
 \qquad g\cdot(U,W)=(gU,gW),
\]
is transitive.
\end{lemma}

\begin{proof}
Let $(U,W)$ and $(U',W')$ be two such pairs. Since $U$ and $U'$ have
the same type, choose an isomorphism of $\cO_m$-modules $f:U\to U'$.
The modules $W$ and $W'$ are free of the same rank $t$, so
\cite[Lemma~2.3]{BaderOnn} extends $f$ to an isomorphism
$\widetilde f:W\to W'$. A second application of the same lemma, now
to the submodules $W,W'\subseteq\cO_m^n$, extends $\widetilde f$ to an
automorphism $g\in\GL_n(\cO_m)$. Then $gU=U'$ and $gW=W'$, proving
transitivity.
\end{proof}

We recall the composition rule for correspondences of finite sets.
For a map $v:S\to T$, write
\[
 (v^*\phi)(x)=\phi(v(x)),\qquad
 (v_*\psi)(y)=\sum_{v(x)=y}\psi(x).
\]
Thus push-forward means summation over fibers. Given finite sets and maps
\[
 X\xleftarrow{a}A\xrightarrow{b}Y
   \xleftarrow{c}B\xrightarrow{d}Z,
\]
form $C=A\times_Y B$, with projections $r:C\to A$ and
$\ell:C\to B$, and put $p=a\circ r$, $q=d\circ\ell$:
\[
\begin{tikzcd}[column sep=large,row sep=large]
 &&C=A\times_Y B\arrow[dl,"r"']\arrow[dr,"\ell"]&&\\
 &A\arrow[dl,"a"']\arrow[dr,"b"]&&B\arrow[dl,"c"']\arrow[dr,"d"]&\\
 X&&Y&&Z.
\end{tikzcd}
\]
The two operators from $C(Z)$ to $C(X)$ coincide:
\begin{equation}\label{eq:finite-correspondence-composition}
 a_*b^*c_*d^*=p_*q^*.
\end{equation}
This follows from the easy fact that $b^*c_*=r_*\ell^*$.

\begin{lemma}\label{lem:incidence-composition}
If $\rho(\lambda)\leq s\leq t\leq n$, then
\begin{equation}\label{eq:incidence-composition}
  B_{\lambda,s}\Radon_{s,t}=B_{\lambda,t}.
\end{equation}
\end{lemma}
\begin{proof}
Introduce the incidence sets
\begin{align*}
 \mathcal X_{\lambda,j}
   &=\{(U,E)\in Z_{\lambda,m}\times\Gr_j(\cO_m^n):U\subseteq E\},\\
 \mathcal F_{s,t}
   &=\{(E,F)\in\Gr_s(\cO_m^n)\times\Gr_t(\cO_m^n):E\subseteq F\},\\
 \mathcal T
   &=\mathcal X_{\lambda,s}\times_{\Gr_s(\cO_m^n)}\mathcal F_{s,t}.
\end{align*}
Thus $\mathcal T$ consists of triples $(U,E,F)$ with
$U\in Z_{\lambda,m}$, $E\in\Gr_s(\cO_m^n)$,
$F\in\Gr_t(\cO_m^n)$, and $U\subseteq E\subseteq F$.
The projections form the diagram
\[
\begin{tikzcd}[column sep=1.6em,row sep=2.2em]
 &&\mathcal T\arrow[dl,"r"']\arrow[dr,"\ell"]&&\\
 &\mathcal X_{\lambda,s}\arrow[dl,"a"']\arrow[dr,"b"]&&
 \mathcal F_{s,t}\arrow[dl,"c"']\arrow[dr,"d"]&\\
 Z_{\lambda,m}&&\Gr_s(\cO_m^n)&&\Gr_t(\cO_m^n).
\end{tikzcd}
\]
Here $a(U,E)=U$, $b(U,E)=E$, $c(E,F)=E$, and $d(E,F)=F$.
Writing $g(U,E,F)=U$ and $f(U,E,F)=F$, the general identity
\eqref{eq:finite-correspondence-composition} gives
\begin{equation}\label{eq:incidence-triple-composition}
 a_*b^*c_*d^*=g_*f^*.
\end{equation}

Now forget the intermediate summand:
\[
 h:\mathcal T\longrightarrow\mathcal X_{\lambda,t},
 \qquad h(U,E,F)=(U,F).
\]
With $\bar g(U,F)=U$ and $\bar f(U,F)=F$, we have
\[
\begin{tikzcd}[column sep=large,row sep=large]
 &\mathcal T\arrow[dl,"g"']\arrow[d,"h"]\arrow[dr,"f"]&\\
 Z_{\lambda,m}&\mathcal X_{\lambda,t}
 \arrow[l,"\bar g"]\arrow[r,"\bar f"']&\Gr_t(\cO_m^n).
\end{tikzcd}
\]
The map $h$ is $\GL_n(\cO_m)$-equivariant. By
Lemma~\ref{lem:stabilizer}, its target is transitive, so all its fibers
have the same cardinality
\[
 N_{\lambda,t,s}
 =\#\{E\in\Gr_s(\cO_m^n):U\subseteq E\subseteq F\}.
\]
This cardinality is positive: a coordinate flag gives an element of
$\mathcal T$, since $\rho(\lambda)\leq s\leq t$.
It follows that $h_*h^*=N_{\lambda,t,s}\id$.
Since $g=\bar g\circ h$ and $f=\bar f\circ h$,
\begin{equation}\label{eq:incidence-unnormalized}
 a_*b^*c_*d^*
 =g_*f^*
 =\bar g_*h_*h^*\bar f^*
 =N_{\lambda,t,s}\bar g_*\bar f^*.
\end{equation}

Obviously,
$$B_{\lambda,s}=const \cdot a_*b^*, \, \Radon_{s,t}=const\cdot c_*d^*,\, B_{\lambda,t}=const\cdot \bar g_*\bar f^*.$$

Hence $$B_{\lambda,s}\Radon_{s,t}=const \cdot B_{\lambda,t}.$$
Since each of the operators $B_{\lambda,s},\Radon_{s,t}, B_{\lambda,t}$ map the constant function 1 to 1, lemma follows.

\end{proof}

For $W\in \Gr_{t}(\cO_m^n)$ put
\[
  N_{\lambda,t}=\#\{U\in Z_{\lambda,m}:U\subseteq W\}.
\]
This count is independent of $W$. Counting incidence pairs in two ways gives
\begin{equation}\label{eq:double-count}
  |\Gr_{t}(\cO_m^n)|N_{\lambda,t}=|Z_{\lambda,m}|M_{\lambda,t}.
\end{equation}
Consequently, with probability inner products on both spaces,
\begin{equation}\label{eq:B-adjoint}
  (B_{\lambda,t}^*v)(W)
   =\frac{1}{N_{\lambda,t}}
       \sum_{\substack{U\in Z_{\lambda,m}\\U\subseteq W}}v(U).
\end{equation}

\section{M\"obius inversion and truncated sine kernels}
\label{sec:mobius}

For a finite partially ordered set $P$, its \emph{M\"obius function}
is the integer-valued function $\mu(x,y)$, defined for $x\leq y$ in $P$
by the recurrence
\[
 \mu(x,x)=1,\qquad
 \mu(x,y)=-\sum_{x\leq z<y}\mu(x,z)\quad\text{if }x<y.
\]
Equivalently,
\[
 \sum_{x\leq z\leq y}\mu(x,z)
 =\begin{cases}1,&x=y,\\0,&x<y.\end{cases}
\]
We apply this definition to the finite lattice of submodules of a
finite $\cO$-module, ordered by inclusion. For submodules $W\subseteq U$,
$[W,U]$ is the set of all submodules of $U$ containing $W$.
The value $\mu(W,U)$ depends only on this interval.
The following formula is well known, see
\cite[Section 3, especially Lemma 3.1 and formula (7)]{BaderOnn} and references therein. We present a proof for the sake of completeness.

\begin{lemma}\label{lem:mobius}
Let $U$ be a finite $\cO$-module and let $W\subseteq U$ be a
$\cO$-submodule. For the M\"obius function of the submodule lattice of $U$,
we have
\begin{equation}\label{eq:mobius}
  \mu(W,U)=
  \begin{cases}
    (-1)^s q^{s(s-1)/2},&U/W\simeq\kk^s,\\
    0,&\pi(U/W)\ne0.
  \end{cases}
\end{equation}
where $s\geq0$ is an integer.
\end{lemma}
\begin{proof}
The map $S\mapsto S/W$ identifies the interval $[W,U]$ with the
submodule lattice of $U/W$. Since the M\"obius function is determined
by its defining recurrence, it suffices to compute $\mu(0,T)$ for a
finite $\cO$-module $T$.

First suppose $T=\kk^s$. For integers $s\geq0$ and $j$, let $N_{s,j}$
be the number of $j$-dimensional subspaces of $\kk^s$, and set
$N_{s,j}=0$ if $j<0$ or $j>s$. We establish the identity
\begin{equation}\label{eq:subspace-generating-function}
 P_s(z):=\sum_{j=0}^sN_{s,j}q^{j(j-1)/2}z^j
       =\prod_{i=0}^{s-1}(1+q^iz).
\end{equation}

First let us show that
\begin{eqnarray}\label{E:equations-N}
 N_{s,j}=N_{s-1,j}+q^{s-j}N_{s-1,j-1}
 \qquad(0\leq j\leq s).
\end{eqnarray}
For $s\geq1$, fix a hyperplane $H\subset\kk^s$.
There are $N_{s-1,j}$ subspaces of dimension $j$ contained in $H$.
Every $j$-dimensional subspace not contained in $H$ intersects $H$
in a $(j-1)$-dimensional subspace $D$. There are $N_{s-1,j-1}$ choices
for $D$. For each such $D$, the subspaces with this intersection are in
bijection with the lines in $\kk^s/D$ not contained in the hyperplane
$H/D\subset \kk^s/D$. Since there are $q^{s-j}$ such lines,
(\ref{E:equations-N}) follows.

Substituting recurrence (\ref{E:equations-N}) into the definition of $P_s$ gives
\[
 P_s(z)=(1+q^{s-1}z)P_{s-1}(z).
\]
Since $P_0(z)=1$, this proves
\eqref{eq:subspace-generating-function}. Setting $z=-1$, for $s>0$
we obtain
\begin{equation}\label{eq:subspace-alternating-sum}
 \sum_{j=0}^sN_{s,j}(-1)^jq^{j(j-1)/2}=0.
\end{equation}
Now induct on $s$. For $s=0$, the assertion is $\mu(0,0)=1$.
For $s>0$, the defining recurrence and the induction hypothesis yield
\begin{align*}
 \mu(0,\kk^s)
   &=-\sum_{L\subsetneq\kk^s}\mu(0,L)\\
   &=-\sum_{j=0}^{s-1}N_{s,j}(-1)^jq^{j(j-1)/2}\\
   &=(-1)^sq^{s(s-1)/2},
\end{align*}
where the last equality follows from
\eqref{eq:subspace-alternating-sum}. This proves the first case.

For the second case, suppose $\pi T\ne0$ and argue by induction on
$|T|$. By induction, every proper submodule $S$ with $\pi S\ne0$
has $\mu(0,S)=0$. Every submodule killed by $\pi$ lies in
\[
 T[\pi]=\{x\in T:\pi x=0\}.
\]
This is a nonzero proper submodule of $T$: multiplication by $\pi$
is nilpotent on the nonzero finite module $T$, and $\pi T\ne0$.
Thus the defining recurrence gives
\[
 \mu(0,T)
   =-\sum_{S\subsetneq T}\mu(0,S)
   =-\sum_{S\subseteq T[\pi]}\mu(0,S)=0,
\]
since $T[\pi]\ne0$ and the sum over all submodules of a nonzero
module is zero by the defining recurrence. This proves the second
case and completes the proof.
\end{proof}

\begin{proposition}
For every finite $\cO$-module $U$, define
\begin{equation}\label{E:a-def}
  a(U)=\frac{1}{|U|}\prod_{j=1}^{\rho(U)}(1-q^j).
\end{equation}
For $U=0$, the empty product gives $a(0)=1$.

Then for any finite $\cO$-module $H$ one has
\begin{equation}\label{prop:mobius-coefficients}
\sum_{U\subseteq H}a(U)=\frac{1}{|H|}.
\end{equation}

\end{proposition}
\begin{proof}
Recall the general M\"obius inversion formula for finite partially ordered
sets (see \cite[Proposition 2]{Rota}; see also references therein).
Let $P$ be a finite partially ordered set with M\"obius function $\mu$,
and let $f,g\colon P\to\mathbb{C}$. Then
\[
 g(y)=\sum_{x\leq y}f(x)\quad\text{for all }y\in P
 \quad\Longleftrightarrow\quad
 f(y)=\sum_{x\leq y}\mu(x,y)g(x)\quad\text{for all }y\in P.
\]
Applying this formula to the lattice of submodules of $U$, with
$g(W)=1/|W|$, we see that the coefficients in
\eqref{prop:mobius-coefficients} must be given by
\[
  a(U)=\sum_{W\subseteq U}\frac{\mu(W,U)}{|W|}.
\]
Put $\rho=\rho(U)$. By Lemma~\ref{lem:mobius}, only $W$ containing
$\pi U$ contribute. These correspond to subspaces of $U/\pi U$.
There are $$\qbinom{\rho}{s}=\prod_{j=0}^{s-1}\frac{q^{\rho-j}-1}{q^{s-j}-1},\,\, 0\leq s\leq \rho,$$
 with $U/W\simeq\kk^s$, and then
$|W|=|U|q^{-s}$. Thus
\[
  a(U)=\frac{1}{|U|}\sum_{s=0}^{\rho}
          \qbinom{\rho}{s}(-1)^s q^{s(s-1)/2+s}
       =\frac{1}{|U|}\prod_{j=1}^{\rho}(1-q^j).
\]
The last equality is the Gaussian binomial identity
\[
  \sum_{s=0}^{\rho}\qbinom{\rho}{s}q^{s(s-1)/2}z^s
   =\prod_{j=0}^{\rho-1}(1+q^jz)
\]
at $z=-q$.
\end{proof}

For $L\in \Gr_{i}(V)$ and $P\in \Gr_{n-i}(V)$ define
\begin{equation}\label{eq:truncated-kernel}
  \kappa_m(L,P)=\frac{1}{|L_m\cap P_m|},
\end{equation}
where $L_m,P_m\subset \Lambda/\pi^m\Lambda$ were defined in (\ref{eq:reduction-subspace}).

\begin{lemma}\label{lem:kernel-convergence}
For every pair $(L,P)$,
\[
  0\leq\kappa_m(L,P)\leq1,\qquad
  \lim_{m\to\infty}\kappa_m(L,P)=s_\Lambda(L,P).
\]
\end{lemma}
\begin{proof}
Choose bases of the free rank-$i$ modules $L\cap\Lambda$ and
$\Lambda/(P\cap\Lambda)$. The restricted quotient map
$$L\cap\Lambda\to \Lambda/(\Lambda\cap P)$$
is represented by a matrix
$M\in M_i(\cO)$, and
\[
  |\det M|=s_\Lambda(L,P).
\]
Indeed, extend a basis of $P\cap\Lambda$ to one of $\Lambda$ and compute
the determinant of the combined generators of $P\cap\Lambda$ and
$L\cap\Lambda$. The identity includes the case $\det M=0$.

The kernel of $M$ modulo $\pi^m$ identifies with $L_m\cap P_m$. $M$ admits the Smith form, namely there exist matrices
$A,B\in GL_i(\cO)$ and numbers
 $b_1,\ldots,b_i\in\bZ_{\geq0}\cup\{+\infty\}$ such that
 $$AMB=diag(\pi^{b_1},\dots,\pi^{b_i}),\,\,b_1\leq \ldots\leq b_i, $$
where we use the convention $\pi^{+\infty}=0$.
Then
\[
  |L_m\cap P_m|=q^{\sum_{j=1}^i\min(b_j,m)},\qquad
  \kappa_m(L,P)=q^{-\sum_j\min(b_j,m)}
       \longrightarrow q^{-\sum_j b_j}=|\det M|.
\]
Here $q^{-\infty}=0$.
\end{proof}

At level $m$, let $T_m:C(\Gr_{i}(\cO_m^n))\to C(\Gr_{n-i}(\cO_m^n))$ be
\begin{equation}\label{eq:Tm}
  (T_mu)(P)=\frac{1}{|\Gr_{i}(\cO_m^n)|}
       \sum_{L\in \Gr_{i}(\cO_m^n)}\kappa_m(L,P)u(L).
\end{equation}
For a type $\lambda$ with at most $i$ parts and largest part at most $m$,
put
\[
  C_{\lambda,m}(L,P)
    =\#\{U\subseteq L\cap P:U\text{ has type }\lambda\},
  \qquad L\in \Gr_{i}(\cO_m^n),\ P\in \Gr_{n-i}(\cO_m^n).
\]

Consider the linear operator, also denoted by $ C_{\lambda,m}$
\[
C_{\lambda,m}:
C(\operatorname{Gr}_i(\mathcal O_m^n))
\longrightarrow
C(\operatorname{Gr}_{n-i}(\mathcal O_m^n))
\]
defined by
\[
(C_{\lambda,m}f)(P)
=
\frac{1}{|\operatorname{Gr}_i(\mathcal O_m^n)|}
\sum_{L\in\operatorname{Gr}_i(\mathcal O_m^n)}
C_{\lambda,m}(L,P)\,f(L).
\]
$\lambda$ may be the empty partition corresponding to the zero submodule.

\begin{proposition}\label{prop:kernel-factorization}
Writing $a_\lambda=a(U)$ for a module of type $\lambda$, one has
\begin{align}
  T_m&=\sum_\lambda a_\lambda C_{\lambda,m},
       \label{eq:kernel-expansion}\\
  C_{\lambda,m}
    &=c_{\lambda,m}B_{\lambda,n-i}^*B_{\lambda,i},
  &c_{\lambda,m}
    &=\frac{N_{\lambda,n-i}M_{\lambda,i}}{|\Gr_{i}(\cO_m^n)|}>0.
       \label{eq:kernel-factorization}
\end{align}
\end{proposition}
\begin{proof}
Apply formula (\ref{prop:mobius-coefficients}) to $H=L\cap P$ and
group submodules by type. There are no types with more than $i$ generators,
since Smith normal form gives at most $i$ cyclic factors for a submodule
of the free rank-$i$ module $L$. This proves
\eqref{eq:kernel-expansion}.

Equations~\eqref{eq:incidence-B} and \eqref{eq:B-adjoint} give
\[
  (B_{\lambda,n-i}^*B_{\lambda,i}u)(P)
    =\frac{1}{N_{\lambda,n-i}M_{\lambda,i}}
      \sum_{\substack{U\subseteq P\\\operatorname{type}(U)=\lambda}}
      \ \sum_{\substack{L\in \Gr_{i}(\cO_m^n)\\U\subseteq L}}u(L).
\]
Reversing the sums makes the numerator
$\sum_L C_{\lambda,m}(L,P)u(L)$. Comparing normalizations proves
\eqref{eq:kernel-factorization}.
\end{proof}

\section{The non-mixed Hodge-Riemann relations}
\label{sec:nonmixed}
The goal of this section is to prove the non-mixed Hodge-Riemann relations stated in Theorem \ref{cor:nonmixed}.

Let $f\in C(\Gr_{n-i}(\cO_m^n))$ satisfy $\Radon_{i-1,n-i}f=0$, and put
$R=\Radon_{i,n-i}$ at this finite level.
Lemma~\ref{lem:incidence-composition} gives
$B_{\lambda,i}Rf=B_{\lambda,n-i}f$. Taking the inner product in
Proposition~\ref{prop:kernel-factorization} therefore yields the exact
sum-of-squares identity
\begin{equation}\label{eq:squares}
  \langle f,T_mRf\rangle
    =\sum_\lambda a_\lambda c_{\lambda,m}
         \|B_{\lambda,n-i}f\|^2.
\end{equation}
All adjoints and norms here use uniform probability measures.
If $\rho(\lambda)<i$, another application of the composition identity gives
\[
  B_{\lambda,n-i}f
    =B_{\lambda,i-1}\Radon_{i-1,n-i}f=0.
\]

Hence
\begin{equation}\label{eq:squares}
  \langle f,T_mRf\rangle
    =\sum_{\lambda:\, \rho(\lambda)=i} a_\lambda c_{\lambda,m}
         \|B_{\lambda,n-i}f\|^2\overset{(\ref{E:a-def})}{=}(-1)^i\sum_{\lambda:\, \rho(\lambda)=i} |a_\lambda| c_{\lambda,m}
         \|B_{\lambda,n-i}f\|^2.
\end{equation}

Hence
\begin{equation}\label{eq:finite-nonnegative}
  (-1)^i\langle f,T_mRf\rangle\geq0.
\end{equation}
In Proposition \ref{E:better-inequal} below, we strengthen this to a strict inequality, which we use in Section \ref{Ss:pf-analytic-thm} to prove Theorem~\ref{thm:analytic}.

\subsection{An improvement of inequality (\ref{eq:finite-nonnegative})}
The goal of this section is to prove the following  refinement of inequality (\ref{eq:finite-nonnegative}).
\begin{proposition}\label{E:better-inequal}
Let $0\leq i\leq n/2$. Let $f\in C(\Gr_{n-i}(V))$ satisfy $\Radon_{i-1,n-i}f=0$. Assume that $f$ is $K_b$-invariant. For every $m\geq b$, regard $f$ as a function on
$\Gr_{n-i}(\cO_m^n)$.
Then one has
\begin{eqnarray}
(-1)^i\langle f,T_mRf\rangle\geq
    q^{-bi}\prod_{j=1}^i(q^j-1)
             \beta_{n,i,b}\|Rf\|^2.
       \label{eq:finite-uniform-bound}
\end{eqnarray}
\end{proposition}
Note that the lower bound is independent of $m$.

We will need some preparations. Its Radon transform $Rf$ is also $K_b$-invariant.
Retain the type
\[
  (b^i)=(\underbrace{b,\ldots,b}_{i\text{ parts}}),\qquad
  (-1)^i a_{(b^i)}=q^{-bi}\prod_{j=1}^i(q^j-1).
\]

\begin{lemma}\label{lem:fixed-type}
For $m\geq b$, $L\in \Gr_{i}(\cO_m^n)$, and $P\in \Gr_{n-i}(\cO_m^n)$,
\begin{equation}\label{eq:fixed-type-kernel}
  C_{(b^i),m}(L,P)=\ind_{\{L_b\subseteq P_b\}}.
\end{equation}
\end{lemma}
\begin{proof}
Every submodule of $\cO_m^n$ of type $(b^i)$ is killed by $\pi^b$,
so it lies in the annihilator
$\cO_m^n[\pi^b]=\pi^{m-b}\cO_m^n$. More precisely, the map
\[
  \theta_{m,b}:\cO_b^n\longrightarrow\cO_m^n[\pi^b],\qquad
  x\bmod\pi^b\longmapsto\pi^{m-b}x\bmod\pi^m,
\]
is a well-defined isomorphism of $\cO$-modules.
Under this identification, modules of type $(b^i)$ correspond to free
rank-$i$ direct summands $U_b\subseteq\cO_b^n$. For the last assertion,
Smith normal form shows that a submodule isomorphic to $\cO_b^i$ has
$i$ Smith factors of full length $b$, hence is a direct summand.

It is easy to see that for every free direct summand $W_m\subseteq\cO_m^n$,
\[
  \pi^{m-b}U_b\subseteq W_m
     \quad\Longleftrightarrow\quad U_b\subseteq W_b.
\]
This can be checked after sending $W_m$ to a coordinate summand.
Thus the modules counted in \eqref{eq:fixed-type-kernel} correspond to
free $i$-summands $U_b$ contained in $L_b\cap P_b$.
Since $U_b$ and $L_b$ have equal cardinality, $U_b\subseteq L_b$ forces
$U_b=L_b$. There is exactly one such module if $L_b\subseteq P_b$,
and none otherwise.
\end{proof}

Put
\begin{equation}\label{eq:beta}
  \beta_{n,i,b}
    =\frac{|\Gr_i(\cO_b^{n-i})|}{|\Gr_i(\cO_b^n)|}>0.
\end{equation}
 For a $K_b$-invariant function $u$ on $\Gr_{i}(V)$,
Lemma~\ref{lem:fixed-type} implies
\begin{equation}\label{eq:fixed-type-operator}
  C_{(b^i),m}u=\beta_{n,i,b}R^*u,
\end{equation}
where $R^*\colon C(Gr_{i}(\cO_m^n))\to C(Gr_{n-i}(\cO_m^n))$ is (adjoint of) the Radon transform.
Both sides of \eqref{eq:fixed-type-operator}
depend only on $P_b$, and the factor relating unconditional and conditional
averages is precisely \eqref{eq:beta}.

Let us prove Proposition \ref{E:better-inequal}.
\begin{proof}
All surviving terms of \eqref{eq:squares} have the same sign. Discarding
every type except $(b^i)$, then applying
\eqref{eq:fixed-type-operator}, gives, for every $m\geq b$,
\begin{align}
  (-1)^i\langle f,T_mRf\rangle
    &\geq q^{-bi}\prod_{j=1}^i(q^j-1)
             \langle f,C_{(b^i),m}Rf\rangle \notag\\
    &=q^{-bi}\prod_{j=1}^i(q^j-1)
             \beta_{n,i,b}\|Rf\|^2.
       \label{eq:finite-uniform-bound}
\end{align}
\end{proof}

\subsection{Proof of Theorem~\ref{thm:analytic}}\label{Ss:pf-analytic-thm}

The finite-level inner product in \eqref{eq:finite-uniform-bound} equals
\[
  \langle f,T_mRf\rangle
    =\int_{P\in\Gr_{n-i}(V)}\int_{L\in \Gr_{i}(V)}
       \overline{f(P)}\,\kappa_m(L,P)(Rf)(L)\dd_\Lambda L\dd_\Lambda P.
\]
The kernels converge pointwise to $s_\Lambda$ and are bounded by $1$
by Lemma~\ref{lem:kernel-convergence}. Both functions are bounded and
the measures have mass $1$. Dominated convergence therefore gives
\[
  \lim_{m\to\infty}\langle f,T_mRf\rangle
     =\langle f,\Sine_{n-i}Rf\rangle.
\]
Passing to the limit in \eqref{eq:finite-uniform-bound} proves
\eqref{eq:uniform-bound}. If $f\ne0$, injectivity of $R$ makes the
right-hand side strictly positive. This proves
Theorem~\ref{thm:analytic}.

For completeness, the constant is explicit in terms of Gaussian binomials:
\begin{equation}\label{eq:grassmann-cardinality}
  |\Gr_i(\cO_a^N)|
     =q^{(a-1)i(N-i)}\qbinom{N}{i},\qquad
  \beta_{n,i,a}
     =q^{-(a-1)i^2}\frac{\qbinom{n-i}{i}}{\qbinom{n}{i}}.
\end{equation}
To count these lifts, fix a decomposition $\cO_a^N=E\oplus F$
lifting a given $i$-plane and a complement over $\kk$. Every summand
reducing to that plane is the graph of a unique map $E\to F$ whose
reduction is zero. There are $q^{(a-1)i(N-i)}$ such maps, proving
\eqref{eq:grassmann-cardinality}.

\subsection{The non-mixed Hodge--Riemann relations}

We now restore the lattice subscripts. Write
$\varphi=\D_{\Lambda,i}f\in\Val^\infty_{i}(V)$. Define
$$\omega_\Lambda:=V_{\Lambda,1}.$$

The product and sine-transform
identities of \cite[Lemmas 11.2--11.3]{AleskerHR} give
\begin{align}
  \varphi\omega_\Lambda^{n-2i+1}
     &=c'_{n,i}\D_{\Lambda,n-i+1}\Radon^\Lambda_{i-1,n-i}f,
     &c'_{n,i}&>0, \label{eq:primitive-translation}\\
  \frac{(-1)^i\overline\varphi\varphi\omega_\Lambda^{n-2i}}
       {\vol_\Lambda}
     &=c_{n,i}(-1)^i
       \langle f,\Sine_{\Lambda,n-i}\Radon^\Lambda_{i,n-i}f\rangle_\Lambda,
     &c_{n,i}&>0. \label{eq:form-translation}
\end{align}
The sine transform in \eqref{eq:primitive-translation} is injective,
including the one-dimensional endpoint case $i=1$. Hence
\begin{equation}\label{eq:primitive-equivalence}
  \varphi\omega_\Lambda^{n-2i+1}=0
     \quad\Longleftrightarrow\quad
     \Radon^\Lambda_{i-1,n-i}f=0.
\end{equation}

\begin{theorem}\label{cor:nonmixed}
For every positive-dimensional $\FF$-vector space $V$, every lattice
$\Lambda\subset V$, and every $0\leq i\leq\dim V/2$, the form
\[
  \varphi\longmapsto
     (-1)^i\degV\bigl(\overline\varphi\varphi
                          \omega_\Lambda^{\dim V-2i}\bigr)
\]
is positive definite on
\[
  \ker\bigl(\omega_\Lambda^{\dim V-2i+1}:
      \Val^\infty_{i}(V)\longrightarrow\Val^\infty_{\dim V-i+1}(V)\bigr).
\]
\end{theorem}
\begin{proof}
For $i=0$ the result is obvious. Assume that $i\geq1$ and write $\varphi=\D_{\Lambda,i}f$ using the sine-transform
isomorphism. If $\varphi\ne0$ is primitive, then $f\ne0$ and
\eqref{eq:primitive-equivalence} gives \eqref{eq:analytic-primitive}.
Theorem~\ref{thm:analytic} makes the right-hand side of
\eqref{eq:form-translation} strictly positive.
\end{proof}

\section{A few simple lemmas}
\label{sec:restriction}

Throughout this section assume $n\geq2$. For a hyperplane $H\subset V$, let $\iota_H:H\hookrightarrow V$ be
the inclusion and write $\varphi|_H=\iota_H^*\varphi$.

\begin{lemma}\label{lem:restriction}
Restriction preserves degree and smoothness, commutes with conjugation,
and is an algebra homomorphism. Moreover,
\begin{equation}\label{eq:lattice-restriction}
  \omega_\Lambda|_H=\omega_{\Lambda\cap H}.
\end{equation}
Consequently, $\omega|_H\in\cC(H)$ whenever $\omega\in\cC(V)$.
\end{lemma}
\begin{proof}
The pullback properties and preservation of smoothness for injective linear
maps are established in \cite[Theorem 9.1]{alesker-non-arch}; pullback also
commutes with conjugation. Let $\Delta_V$ and $\Delta_H$ be the diagonal
inclusions.

For any two injective linear maps between finite dimensional $\FF$-vector spaces
$$f\colon X_1\to X_2,\,\, g\colon Y_1\to Y_2$$ and for any two smooth valuations $\phi\in \Val^\infty(X_2)$ and $\psi\in \Val^\infty(Y_2)$ one has
\begin{eqnarray}\label{E:pull-back-exter}
(f\times g)^*(\phi\boxtimes \psi)=f^*\phi\boxtimes g^*\psi.
\end{eqnarray}
Indeed, if either $f=Id$ or $g=Id$, this follows from \cite[Proposition 12.3]{alesker-non-arch}. The general case follows from these special cases and the property
$$(F\circ G)^*=G^*\circ F^*$$
proven in \cite[Theorem 9.1(2)]{alesker-non-arch}. One takes $F=f\times Id,\, G=Id\times g$.

Using (\ref{E:pull-back-exter}) we obtain
\begin{align*}
  \iota_H^*(\varphi\psi)
    &=\iota_H^*\Delta_V^*(\varphi\boxtimes\psi)\\
    &=\Delta_H^*(\iota_H\times\iota_H)^*(\varphi\boxtimes\psi)\\
    &=\Delta_H^*(\iota_H^*\varphi\boxtimes\iota_H^*\psi)
      =(\varphi|_H)(\psi|_H).
\end{align*}
 The intermediate exterior product
need not be smooth: pullback is defined on continuous valuations, which
is sufficient for the displayed computation.

For every line $\ell\subset H$, both sides of
\eqref{eq:lattice-restriction} assign mass $1$ to
$\ell\cap\Lambda=\ell\cap(\Lambda\cap H)$. Degree-one valuations are
determined by these measures on lines. Restricting the positive sum in
\eqref{eq:cone1} proves the last assertion.
\end{proof}

We also use the following obvious property:
\begin{equation}\label{eq:detection}
  \varphi\in\Val^\infty_{i}(V),\ i\leq n-1,\quad
  \varphi|_H=0\text{ for every hyperplane }H
     \quad\Longrightarrow\quad\varphi=0.
\end{equation}

Fix a lattice $\Lambda\subset V$ and write
$\vol_{\Lambda,H}=\vol_{\Lambda\cap H}$ for the normalized density
on a hyperplane $H$. Let $d_\Lambda H$ be the invariant probability measure
on $\Gr_{n-1}(V)$.

\begin{lemma}\label{lem:hyperplane-integration}
There is a constant $\beta>0$ depending on $n$ and the field $\FF$ only such that, for every
$\eta\in\Val^\infty_{n-1}(V)$,
\begin{equation}\label{eq:hyperplane-integration}
  \frac{\eta\omega_\Lambda}{\vol_\Lambda}
    =\beta\int_{\Gr_{n-1}(V)}
          \frac{\eta|_H}{\vol_{\Lambda,H}}\dd_\Lambda H.
\end{equation}
\end{lemma}
\begin{proof}
Use the lattice trivializations of Section~\ref{sec:transforms}. Then $\eta$ is identified with a function from $C^\infty(Gr_{n-1}(V))$.
Then, under this identification, both sides of (\ref{eq:hyperplane-integration})  are $GL(\Lambda)$-invariant linear functional functionals on $\eta\in C^\infty(Gr_{n-1}(V))$.
Then they have to be proportional. If we take $\eta=\omega_\Lambda^{n-1}$, then by \cite[Proposition 14.3]{alesker-non-arch} the proportionality constant is positive.
\end{proof}

\begin{corollary}\label{cor:positive-restriction}
Let $\eta\in\Val^\infty_{n-1}(V)$ be real and suppose $\eta|_H$ is a nonnegative
density for every hyperplane $H$. If $\eta\omega=0$ for some
$\omega\in\cC(V)$, then $\eta=0$.
\end{corollary}
\begin{proof}
Fix a positive Lebesgue measure $\nu_V$ on $V$.
Write $\omega=\sum_\alpha a_\alpha\omega_{\Lambda_\alpha}$, with
$a_\alpha>0$, and put $d_\alpha=\vol_{\Lambda_\alpha}/\nu_V>0$.
Formula~\eqref{eq:hyperplane-integration} gives
\[
  0=\frac{\eta\omega}{\nu_V}
    =\sum_\alpha a_\alpha d_\alpha \beta
       \int_{\Gr_{n-1}(V)}
          \frac{\eta|_H}{\vol_{\Lambda_\alpha,H}}\dd_{\Lambda_\alpha}H.
\]
Each integral is nonnegative and every coefficient is positive, so each
integral vanishes. Its integrand is a continuous nonnegative function,
namely the lattice-trivialized section associated with the smooth
valuation $\eta$.
The integrand therefore vanishes everywhere.
\end{proof}

The following lemma is stated in \cite[\S 19.3]{alesker-non-arch}.
\begin{lemma}\label{lem:invariant-duality}
The algebra $\Val^\infty(V)^{K_a}$ is finite-dimensional, and its Poincar\'e
pairings
\[
  \Val^\infty_{j}(V)^{K_a}\times\Val^\infty_{n-j}(V)^{K_a}\longrightarrow \Val^\infty_n(V),
  \qquad (x,y)\longmapsto xy,
\]
are perfect. In particular,
\begin{equation}\label{eq:equal-dimensions}
  \dim\Val^\infty_{j}(V)^{K_a}=\dim\Val^\infty_{n-j}(V)^{K_a}.
\end{equation}
\end{lemma}

\section{Induction and mixed hard Lefschetz}
\label{sec:mixed-hl}

We now prove Theorem~\ref{thm:main} by induction on $n$.
At dimension $n$, the order is to derive mixed hard Lefschetz from mixed
Hodge--Riemann in dimension $n-1$, and then to derive mixed Hodge--Riemann
from mixed hard Lefschetz in dimension $n$ and
Theorem~\ref{cor:nonmixed}. The latter has already been proved in every
dimension, independently of this induction.

For $n=1$, the result is obvious.
Suppose $n\geq2$ and both mixed assertions hold in dimension $n-1$ for
every tuple in the corresponding cone. Fix $0\leq i\leq n/2$, put
$r=n-2i$, and choose $\omega_1,\ldots,\omega_r\in\cC(V)$.

\begin{proposition}\label{prop:mixed-injectivity}
Multiplication by $\Omega=\omega_1\cdots\omega_r$ is injective on
$\Val^\infty_{i}(V)$.
\end{proposition}
\begin{proof}
For $r=0$ the map is the identity. Suppose $r\geq1$ and
\begin{equation}\label{eq:HL-kernel}
  \varphi\Omega=0.
\end{equation}
For every hyperplane $H$, Lemma~\ref{lem:restriction} gives
\begin{equation}\label{eq:restricted-primitive}
  \varphi|_H(\omega_1|_H)\cdots(\omega_r|_H)=0.
\end{equation}
All the restricted classes lie in $\cC(H)$. Since
$i\leq(n-1)/2$ and $r=(n-1)-2i+1$, equation
\eqref{eq:restricted-primitive} is exactly the mixed primitive condition
in dimension $n-1$, with Lefschetz factors
$\omega_1|_H,\ldots,\omega_{r-1}|_H$ and additional primitive factor
$\omega_r|_H$. By induction,
\begin{equation}\label{eq:restricted-positive}
  (-1)^i\overline{\varphi|_H}\,\varphi|_H
           (\omega_1|_H)\cdots(\omega_{r-1}|_H)\geq0,
\end{equation}
with equality precisely when $\varphi|_H=0$. This is an inequality of
real densities on $H$.

Set
\[
  \eta=(-1)^i\overline\varphi\varphi\omega_1\cdots\omega_{r-1}
         \in\Val^\infty_{n-1}(V).
\]
Its degree is $2i+r-1=n-1$, it is real, and its restrictions are
nonnegative by \eqref{eq:restricted-positive}. Equation
\eqref{eq:HL-kernel} implies $\eta\omega_r=0$.
Corollary~\ref{cor:positive-restriction} gives $\eta|_H=0$ for every
$H$, and the strictness in \eqref{eq:restricted-positive} gives
$\varphi|_H=0$. The property \eqref{eq:detection} yields
$\varphi=0$.
\end{proof}

\begin{proposition}\label{prop:mixed-surjectivity}
Multiplication by $\Omega$ maps $\Val^\infty_{i}(V)$ onto $\Val^\infty_{n-i}(V)$.
\end{proposition}
\begin{proof}
Given $\psi\in\Val^\infty_{n-i}(V)$, choose a common $K_a$ fixing $\psi$ and
all the $\omega_j$. Multiplication by $\Omega$ restricts to an injective map
\[
  \Val^\infty_{i}(V)^{K_a}\longrightarrow\Val^\infty_{n-i}(V)^{K_a}
\]
by Proposition~\ref{prop:mixed-injectivity}. The two spaces are finite-dimensional
and have equal dimensions by Lemma~\ref{lem:invariant-duality}, so the map
is onto. A preimage of $\psi$ in the fixed space is a smooth preimage in
$\Val^\infty_{i}(V)$.
\end{proof}

This proves mixed hard Lefschetz in dimension $n$ for every tuple in
$\cC(V)$, using only the lower-dimensional mixed Hodge--Riemann theorem.

\section{Mixed Hodge--Riemann relations}
\label{sec:mixed-hr}

Fix $0\leq i\leq n/2$, put $r=n-2i$, and choose
$\omega_0,\omega_1,\ldots,\omega_r\in\cC(V)$. Let
$0\ne\varphi\in P^i(\omega_0,\Omega)$, i.e.,
$$\phi\omega_0\omega_1\dots\omega_r=0.$$

 Choose a reference lattice
$\Lambda_*$ and put $\ell=\omega_{\Lambda_*}$. For $0\leq t\leq1$ set
\begin{equation}\label{eq:path}
  \omega_j(t)=(1-t)\ell+t\omega_j\quad(0\leq j\leq r),
  \qquad \Omega_t=\omega_1(t)\cdots\omega_r(t).
\end{equation}
For $r=0$, set $\Omega_t=1$. The elements $\omega_j(t)$ belong to
$\cC(V)$ for all $t\in[0,1]$ and all $0\leq j\leq r$. Choose a common $K_a$ fixing
$\varphi$, $\ell$, and the $\omega_j$. It then fixes every class along
the path. Work in the single finite-dimensional algebra
\[
  E^j=\Val^\infty_{j}(V)^{K_a}.
\]

Fix a positive Lebesgue measure $\nu_V$ on $V$.
Put
\begin{align}
  B_t(x,y)&=(-1)^i\frac{\overline{x}y\Omega_t}{\nu_V},
      &&x,y\in E^i, \label{eq:path-form}\\
  P_t&=\ker\bigl(\omega_0(t)\Omega_t:
          E^i\longrightarrow E^{n-i+1}\bigr).
      \label{eq:path-primitive}
\end{align}
Each $B_t$ is Hermitian because all the classes $\omega_j(t)$ are real.

\begin{lemma}\label{lem:full-nondegeneracy}
The form $B_t$ is nondegenerate on $E^i$ for every $t$.
\end{lemma}
\begin{proof}
Mixed hard Lefschetz in dimension $n$, just proved in
Section~\ref{sec:mixed-hl}, makes multiplication by $\Omega_t$ an
isomorphism. Its restriction $E^i\to E^{n-i}$ is also an isomorphism,
by injectivity and \eqref{eq:equal-dimensions}. Combine this with the
perfect Poincar\'e pairing of Lemma~\ref{lem:invariant-duality}.
\end{proof}

Assume first that $i\geq1$ and set $W_t=\omega_0(t)E^{i-1}$.
Mixed hard Lefschetz in degree $i-1$, applied to the $r+2$ factors
consisting of two copies of $\omega_0(t)$ and the factors of $\Omega_t$,
gives an isomorphism
\begin{equation}\label{eq:Mt}
  M_t:E^{i-1}\longrightarrow E^{n-i+1},\qquad
  z\longmapsto z\omega_0(t)^2\Omega_t.
\end{equation}
In particular, multiplication by $\omega_0(t)$ is injective on $E^{i-1}$.

\begin{lemma}\label{lem:orthogonal-decomposition}
For every $t\in[0,1]$,
\begin{equation}\label{eq:orthogonal-decomposition}
  E^i=W_t\oplus P_t,\qquad P_t=W_t^{\perp_{B_t}},
\end{equation}
and both $B_t|_{W_t}$ and $B_t|_{P_t}$ are nondegenerate.
\end{lemma}
\begin{proof}
For $u,v\in E^{i-1}$,
\[
  B_t(\omega_0(t)u,\omega_0(t)v)
       =(-1)^i\frac{\bigl(\overline u v\omega_0(t)^2\Omega_t\bigr)}{\nu_V}.
\]
This form on $E^{i-1}$ is nondegenerate by \eqref{eq:Mt} and perfect
Poincar\'e duality. Injectivity of multiplication by $\omega_0(t)$
therefore proves nondegeneracy on $W_t$.

For $x\in E^i$, orthogonality to $W_t$ is equivalent to
\[
  \frac{\bigl(\overline x y\omega_0(t)\Omega_t\bigr)}{\nu_V}=0
       \quad\text{for every }y\in E^{i-1}.
\]
By the perfect pairing of $E^{i-1}$ with $E^{n-i+1}$, this is equivalent
to $\overline x\omega_0(t)\Omega_t=0$. Since all the classes are real,
it is equivalent to $x\in P_t$. Thus $P_t=W_t^{\perp_{B_t}}$.
Lemma~\ref{lem:full-nondegeneracy} and nondegeneracy on $W_t$ now give
the direct sum and nondegeneracy on $P_t$.
\end{proof}

The primitive subspace varies continuously with $t$. Indeed, the maps
$M_t$ depend polynomially on $t$ and are invertible for every $t$, so
$M_t^{-1}$ depends continuously on $t$. The formula
\begin{equation}\label{eq:projection}
  \Pi_t x=x-\omega_0(t)M_t^{-1}\bigl(x\omega_0(t)\Omega_t\bigr)
\end{equation}
defines a continuous family of projections onto $P_t$ with kernel $W_t$.
Thus $P_t$ is a continuous family of subspaces of fixed dimension
$\dim E^i-\dim E^{i-1}$.

In local continuous frames, the restricted forms $B_t|_{P_t}$ are
continuous matrices and are nondegenerate by
Lemma~\ref{lem:orthogonal-decomposition}. Their signatures are locally
constant, hence constant on $[0,1]$. At $t=0$ all the classes equal
$\ell$, so
\[
  \Omega_0=\ell^{n-2i},\qquad
  P_0=E^i\cap\ker\ell^{n-2i+1}.
\]
Theorem~\ref{cor:nonmixed} makes $B_0|_{P_0}$ positive definite.
Constancy of signature makes $B_1|_{P_1}$ positive definite as well.
Since $\varphi\in P_1$, this gives
\[
  (-1)^i\frac{\overline\varphi\varphi\Omega}{\nu_V}>0.
\]

For $i=0$, $E^0=\bC$ and $P_t=E^0$, since the target in
\eqref{eq:path-primitive} has degree $n+1$. The forms $B_t$ are
nondegenerate by Lemma~\ref{lem:full-nondegeneracy} and positive at
$t=0$ by Theorem~\ref{cor:nonmixed}; constancy of signature gives the
same conclusion directly.

This proves mixed Hodge--Riemann in dimension $n$, completes the simultaneous
induction, and proves Theorem~\ref{thm:main}.

\end{document}